\documentclass[11pt,a4paper]{amsart}

\usepackage{amsmath,amssymb,amsthm}
\usepackage{mathtools}
\usepackage{graphicx}
\usepackage{hyperref}

\numberwithin{equation}{section}

\newtheorem{theorem}{Theorem}[section]
\newtheorem{lemma}[theorem]{Lemma}
\newtheorem{proposition}[theorem]{Proposition}
\newtheorem{corollary}[theorem]{Corollary}

\theoremstyle{definition}
\newtheorem{definition}[theorem]{Definition}

\theoremstyle{remark}
\newtheorem{remark}[theorem]{Remark}

\begin{document}

\title{Cycle Counts in a Geometric Random Graph on the Discrete Circle}

\author{Xinxu Yao}
\address{Centre for Mathematical Sciences, Lund University, Box 118, 221 00 Lund, Sweden}
\curraddr{Department of Mathematics, University of Luxembourg, Maison du Nombre, 6 Avenue de la Fonte, L-4364 Esch-sur-Alzette, Luxembourg}
\email{yao.xinxu@uni.lu}

\begin{abstract}
This paper studies a geometric random graph model on the discrete circle $\mathbb Z/N\mathbb Z$, in which an edge between distinct vertices $u$ and $v$ is present independently with probability
\[p(u,v)=\min \left\{ \frac {c}{N^{1-\alpha} \rho(u,v)^\alpha},1 \right\},\quad 0<\alpha<1, \]
where $\rho(u,v)$ is the graph distance. The main focus is on the number of cycles of a fixed length, which provides a natural measure of the deviation from a tree-like structure. The expected number of $k$-cycles is shown to exhibit different asymptotic regimes depending on the relationship between $k$ and the decay parameter $\alpha$. More precisely, it converges to a finite constant when $k(1-\alpha)>1$, grows logarithmically in the critical case $k(1-\alpha)=1$, and grows polynomially when $k(1-\alpha)<1$. In addition, when $\alpha<2/3$, the number of $k$-cycles is asymptotically Poisson distributed.
\end{abstract}


\maketitle

\section{Introduction}
\subsection{Model Setting}

We consider a one-dimensional random graph on the discrete circle
\[
T_N = \mathbb{Z}/N\mathbb{Z}.
\]
The connection probability between two distinct vertices $u$ and $v$ is given by
\begin{align} \label{eq:puv}
    p(u,v)=\min\left\{\frac{c}{N^{1-\alpha}\rho(u,v)^{\alpha}},1\right\},
    \qquad 0<\alpha<1,
\end{align}
where
\[
\rho(u,v)=\min\{|u-v|,\,N-|u-v|\}
\]
denotes the toroidal distance on $T_N$.
Thus the connection probability depends only on the distance between the vertices, and we may also write it as $p(r)$, where $r=\rho(u,v)$.

Note that the powers of \(N\) and
\(\rho(u,v)\) are chosen so that the mean degree has a finite, non-zero limit.

This model may be viewed as a one-dimensional specialization of a more general class of geometric random graphs with distance-dependent connection probabilities.
Power-law kernels of the form $\rho^{-\alpha}$ with exponent smaller than the dimension also arise naturally in long-range percolation. For instance, Hutchcroft~\cite{Hutchcroft2024} showed that for critical long-range percolation on the $d$-dimensional hierarchical lattice, in which $x$ and $y$ are connected with probability $1-\exp(-\beta\|x-y\|^{-d-\sigma})$ for some $0<\sigma<d$, the two-point function $\mathbb{P}_{\beta_c}(x\leftrightarrow y)$ is of order $\|x-y\|^{-(d-\sigma)}$. Our kernel has similar form with $d=1$.

\subsection{Previous Results}
The study of random graphs originates from the classical Erd\H{o}s--R\'enyi model, in which each pair of distinct vertices is connected independently with probability $c/N$. A detailed description of its largest components at criticality was obtained by Aldous~\cite{A_RG}: in the critical window, the rescaled sizes of the largest components converge to the excursion lengths of a Brownian motion with parabolic drift, and each such component is asymptotically a tree with finitely many additional edges. This description relies on the graph being locally tree-like, with only finitely many short cycles. Thus the cycle structure is a key ingredient in understanding the largest components near criticality.

Extensions of this framework include inhomogeneous random graphs, where edge probabilities depend on vertex types or weights (see, e.g., \cite{BJR_IRG, NorrosReittu2006}), and geometric long-range random graphs, where edge probabilities typically decay with spatial distance according to a power law.
For inhomogeneous random graphs, the relation between cycles and the phase transition goes back to an idea of Turova~\cite{TTL}, discussed in~\cite[Section~17]{BJR_IRG}: the giant component should appear exactly when the limiting expected numbers of cycles cease to be summable.
This was proved in~\cite[Corollary~17.7]{BJR_IRG} under the assumption that the kernel is square-integrable, an assumption that fails for slowly decaying power-law kernels such as~\eqref{eq:puv}.

Napolitano and Turova~\cite{NT_IRG} introduced and studied a class of inhomogeneous random graphs on a discrete $d$-dimensional torus, which includes the model with edge probabilities
\[
p(u,v)=\min\left\{\frac{c}{N^{d-\alpha}\rho(u,v)^\alpha},1\right\},
\]
where $\rho(u,v)$ denotes the distance between vertices $u$ and $v$. This model exhibits a phase transition for the largest connected component analogous to that of the Erd\H{o}s--R\'enyi graph, while local characteristics may behave quite differently; in particular, \cite{NT_IRG} identified the order of growth of the expected number of triangles.

The particular case $d=2$ and $\alpha=1$ was further investigated by Goriachkin and Turova~\cite{GVT_IRG}, who studied the scaling of the largest connected components in the critical regime, where cycle counts play an important role in the analysis.

In the present paper, we consider the one-dimensional version of this model and focus on cycle counts. We determine, for every fixed $k\ge3$, the asymptotics of the expected number of $k$-cycles in sub-critical and critical regime: an explicit limit in terms of the Fourier coefficients of the kernel when $\alpha<1-1/k$, and the exact coefficient of $\log N$ when $\alpha=1-1/k$. For $k=3$, this refines the orders of growth obtained in~\cite{NT_IRG}, and our results agree with those of~\cite{NT_IRG} when $d=1$. We further show that for $\alpha<2/3$ the cycle counts are asymptotically Poisson, and that the summability of their limiting expectations is equivalent to the giant-component threshold. It shows that this correspondence, established in~\cite[Corollary~17.7]{BJR_IRG} for square-integrable kernels, also holds for our model in the range $1/2\le\alpha<2/3$, where the kernel is not square-integrable and the result of~\cite{BJR_IRG} does not apply.

For $\alpha\ge2/3$, by contrast, short cycles proliferate. This suggests that the critical behaviour of the largest components may differ between the two regimes.

\section{Main Results}
\subsection{Degree Distribution and Phase Transition}
\label{sec:degree_crit}

For any vertex $v\in T_N$, let
\[
D_v(N):=\sum_{u\neq v}X_{u,v}
\]
denote its degree in $\mathcal G_N$, where $X_{u,v}$
is the indicator of the edge $\{u,v\}$.
By translation invariance, the distribution of $D_v(N)$
is independent of $v$.

Write $\lambda_N:=\mathbb E[D_v(N)]$ and define
\[
\lambda:=\frac{2^\alpha c}{1-\alpha}.
\]
The following proposition characterizes the asymptotic
degree distribution.

\begin{proposition}[Asymptotic degree distribution]
\label{thm:cf-poisson}
The expected degree satisfies
\begin{equation}\label{eq:lambdaN}
\lambda_N
=\lambda+\frac{2c\zeta(\alpha)}{N^{1-\alpha}}
+O(N^{-1}),
\end{equation}
where $\zeta$ is the Riemann zeta function.
Moreover, uniformly in $t\in\mathbb R$ and $v\in T_N$,
\[
\phi_{D_v(N)}(t)
=\exp\!\big(\lambda(e^{it}-1)\big)
\left(1+O(N^{-(1-\alpha)})\right).
\]
Hence,
\[
D_v(N)\xrightarrow{d}\mathrm{Poisson}(\lambda).
\]
\end{proposition}

The limiting mean degree $\lambda$ also governs the
phase transition of $\mathcal G_N$.
Applying Theorem~3.1 of \cite{NT_IRG} with $d=1$
and $X_u\equiv\sqrt{c}$, we obtain the following corollary.

\begin{corollary}[Phase transition]\label{cor:c-crit}
Let $C_1$ denote the largest connected component of
$\mathcal G_N$. The critical value of $c$ is given by
\[
c_{\mathrm{crit}}=\frac{1-\alpha}{2^\alpha}.
\]
As $N\to\infty$, the following assertions hold:
\begin{enumerate}
    \item If $c<c_{\mathrm{crit}}$, then
    \[
    \frac{|C_1|}{\log N}
    \xrightarrow{P}
    \frac{1}{\lambda-1-\log\lambda}.
    \]

    \item If $c>c_{\mathrm{crit}}$, then
    \[
    \frac{|C_1|}{N}\xrightarrow{P}\beta_\lambda,
    \]
    where $\beta_\lambda$ is the unique positive solution of
    \[
    \beta=1-e^{-\lambda\beta}.
    \]
\end{enumerate}
\end{corollary}

\subsection{Asymptotic Expectation of Cycle Counts}
\label{sec:main_theorem_cycles}

Let
\[
K_N:=\big\{\{u,v\}:u,v\in T_N,\ u\neq v\big\}
\]
be the set of all possible edges on $T_N$.
For any $H\subseteq K_N$, let $V(H)$ denote the set
of vertices incident to the edges in $H$, and let
$\deg_H(v)$ denote the degree of $v$ in the graph
$(V(H),H)$.

\begin{definition}[$k$-cycle]\label{def:kcycle_main}
For $k\geq 3$, a set of edges $C\subseteq K_N$
is called a $k$-cycle if
\begin{enumerate}
    \item $|C|=k$;
    \item $(V(C),C)$ is connected;
    \item $\deg_C(v)=2$ for every $v\in V(C)$.
\end{enumerate}
\end{definition}

Let $C_k(N)$ denote the number of $k$-cycles in
$\mathcal G_N$, and write $C_k$ whenever the
dependence on $N$ is clear from the context.

Unlike the asymptotic degree distribution, the
asymptotic behaviour of cycle counts depends not only
on the limiting mean degree $\lambda$, but also on
the geometric parameter $\alpha$.
For each fixed $k\geq 3$, the expected number of
$k$-cycles exhibits three distinct asymptotic regimes
separated by the threshold
\begin{align}
    \alpha_k:=1-\frac{1}{k}.
\end{align}
To state the main result, define
\begin{align} \label{def:am}
    a(m):=2\int_0^{1/2}u^{-\alpha}
\cos(2\pi m u)\,du,
\qquad m\in\mathbb N,
\end{align}
and
\begin{align} \label{def:Aalpha}
    A_\alpha:=
2(2\pi)^{\alpha-1}\Gamma(1-\alpha)
\sin\left(\frac{\pi\alpha}{2}\right).
\end{align}

\begin{theorem}[Expected cycle counts]
\label{thm:main_cycles}
For every fixed integer $k\geq 3$, the following
asymptotic results hold as $N\to\infty$.

\begin{enumerate}
    \item If $\alpha<\alpha_k$, then
    $\sum_{m=1}^{\infty}a(m)^k<\infty$ and
    \begin{equation}\label{eq:main-cycles-super}
        \mathbb E[C_k]
        =
        \frac{c^k}{2k}
        \left(
            a(0)^k+2\sum_{m=1}^{\infty}a(m)^k
        \right)
        +o(1).
    \end{equation}

    \item If $\alpha=\alpha_k$, then
    \begin{equation}\label{eq:main-cycles-critical}
        \mathbb E[C_k]
        =
        \frac{c^k A_\alpha^k}{k}\log N
        +O(1).
    \end{equation}

    \item If $\alpha>\alpha_k$, then
    \begin{equation}\label{eq:main-cycles-sub}
        \mathbb E[C_k]
        =
        \Theta\!\left(N^{1-k(1-\alpha)}\right).
    \end{equation}
\end{enumerate}
\end{theorem}

For $\alpha<2/3$, Theorem~\ref{thm:main_cycles}
ensures that the limiting expected number of $k$-cycles
\[
\gamma_k:=\lim_{N\to\infty}\mathbb E[C_k(N)]
\]
is finite for every $k\geq 3$.
We next relate the summability of these limiting
expectations to the phase transition of $\mathcal G_N$.

\begin{proposition}[Summability of limiting cycle counts]
\label{pro:5.6.1}
Assume $\alpha<2/3$. Then, as $k\to\infty$,
\[
\gamma_k=\frac{\lambda^k}{2k}(1+o(1)).
\]
Consequently,
\[
\sum_{k=3}^{\infty}\gamma_k<\infty
\quad\Longleftrightarrow\quad
\lambda<1.
\]
\end{proposition}

Thus, for $\alpha<2/3$, the threshold for the
summability of the limiting expected cycle counts
coincides with the threshold for the emergence of
a giant component established in
Corollary~\ref{cor:c-crit}.

\begin{remark}[Comparison with inhomogeneous random graphs]
Corollary 17.7 of \cite{BJR_IRG} establishes the
correspondence between the summability of limiting
cycle expectations and the giant-component threshold
under the square-integrability condition
\[
\iint \kappa(x,y)^2\,dx\,dy<\infty.
\]
For our model, this condition holds if and only if
$\alpha<1/2$.

Proposition~\ref{pro:5.6.1} shows that this correspondence
remains valid throughout the larger regime $\alpha<2/3$,
including the range $1/2\leq\alpha<2/3$ in which the
kernel is not square-integrable.

For $\alpha\geq2/3$, however, Theorem~\ref{thm:main_cycles}
implies that $\gamma_3=\infty$ for every $c>0$.
Hence the summability of limiting cycle expectations
is no longer governed by the giant-component threshold.
\end{remark}

\subsection{Poisson Limit for Cycle Counts}
\label{sec:poisson_limit}

Having established the asymptotic expectations of
cycle counts, we now investigate their limiting
distributions.

\begin{theorem}[Poisson limit for cycle counts]
\label{thm:poisson}
Assume $0<\alpha<2/3$. Then, for every fixed
integer $k\geq 3$,
\[
C_k(N)\xrightarrow{d}\operatorname{Poisson}(\gamma_k),
\]
where
\[
\gamma_k
=
\frac{c^k}{2k}
\left(a(0)^k+2\sum_{m=1}^{\infty}a(m)^k\right).
\]
\end{theorem}

Identifying $u\in T_N$ with $u/N$, the graph $\mathcal G_N$ can be viewed as an inhomogeneous random graph in the sense of~\cite{BJR_IRG} on the continuous torus, with kernel $\kappa(x,y)=c\,d(x,y)^{-\alpha}$, and $\gamma_k$ formally corresponds to the quantity $\beta_k(\kappa)$ of~\cite[Section~17]{BJR_IRG}. Since $\kappa$ is unbounded and the vertex positions are deterministic, the convergence of expected cycle counts in~\cite[Theorem~17.1]{BJR_IRG} is not available here; this convergence is provided by Theorem~\ref{thm:main_cycles}. It is then natural to expect that Theorem~\ref{thm:poisson} could also be derived from the general results of~\cite[Section~17]{BJR_IRG}. We do not pursue this approach, and instead give a self-contained proof in Subsection~\ref{proof-poi}, which gives an $O(N^{-(1-\alpha)})$ bound on the contribution of overlapping cycles to each fixed factorial moment.

\begin{remark}\label{rem:poisson}
(i) \emph{Comparison with the Erd\H{o}s--R\'enyi graph.}
By Proposition~\ref{thm:cf-poisson}, the degree distribution of $\mathcal G_N$ has the same limit as in the Erd\H{o}s--R\'enyi graph with mean degree $\lambda$, for which the number of $k$-cycles converges to $\operatorname{Poisson}(\lambda^k/(2k))$. Since $ca(0)=\lambda$, Theorem~\ref{thm:poisson} gives
\[
\gamma_k=\frac{\lambda^k}{2k}\left(1+2\sum_{m=1}^{\infty}\left(\frac{a(m)}{a(0)}\right)^k\right),
\]
so the geometry of the model is invisible in the degrees but appears in the cycle counts through the correction term.

(ii) \emph{On the restriction $\alpha<2/3$.}
For $\alpha\ge2/3$ we have $\gamma_3=\infty$, so a Poisson limit with finite mean cannot hold for $k=3$, nor jointly for all $k\ge3$. For $k\ge4$ and $2/3\le\alpha<1-1/k$, however, $\mathbb{E}[C_k]$ still converges by Theorem~\ref{thm:main_cycles}. Our direct proof does not cover this range, since the restriction enters through the bound~\eqref{eq:terminal_mass}, where terminal graphs may contain triangles. It seems plausible that $C_k$ is still asymptotically $\operatorname{Poisson}(\gamma_k)$ in this range, for instance via a truncation argument in the spirit of~\cite[Section~17]{BJR_IRG}.

(iii) \emph{Beyond the threshold.}
For $\alpha>1-1/k$, the lower bound in the proof of Theorem~\ref{thm:main_cycles} indicates that $\mathbb{E}[C_k]$ is dominated by cycles whose vertices lie at bounded distance from each other. The count is then a sum of many weakly dependent local contributions, and one may expect a Gaussian limit after normalisation. The critical case $\alpha=1-1/k$ also remains open.
\end{remark}

\section{Proofs}
\subsection{Proof of Proposition 2.1}

\begin{proof}
By translation invariance, it suffices to consider $v=0$.
For all sufficiently large $N$,
\[
\lambda_N
=2cN^{-(1-\alpha)}
\sum_{r=1}^{\lfloor N/2\rfloor}r^{-\alpha}
+O(N^{-1}).
\]
Using the asymptotic expansion
\[
\sum_{r=1}^{M}r^{-\alpha}
=\frac{M^{1-\alpha}}{1-\alpha}
+\zeta(\alpha)+O(M^{-\alpha}),
\]
we obtain
\[
\lambda_N
=\lambda+\frac{2c\zeta(\alpha)}{N^{1-\alpha}}
+O(N^{-1}),
\qquad
\lambda=\frac{2^\alpha c}{1-\alpha}.
\]

Since $\max_{u\neq0}p(u,0)=cN^{-(1-\alpha)}$,
we have
\[
\sum_{u\neq0}p(u,0)^2
\leq cN^{-(1-\alpha)}\lambda_N
=O(N^{-(1-\alpha)}).
\]
By independence and the expansion
$\log(1+z)=z+O(|z|^2)$ as $z\to0$, we obtain
\begin{align*}
\phi_{D_0(N)}(t)
&=\exp\left(
\sum_{u\neq0}
\log\bigl(1+p(u,0)(e^{it}-1)\bigr)
\right)\\
&=\exp\left(
\lambda_N(e^{it}-1)
+O\left(\sum_{u\neq0}p(u,0)^2\right)
\right)\\
&=\exp\left(\lambda(e^{it}-1)\right)
\left(1+O(N^{-(1-\alpha)})\right),
\end{align*}
uniformly in $t\in\mathbb R$, since $|e^{it}-1|\leq2$.
The asserted convergence in distribution follows from
L\'evy's continuity theorem~\cite[Theorem~26.3]{BillingsleyPam}.
\end{proof}

\subsection{Lemma Fourier Estimates}

For all sufficiently large $N$, we write
\[
p(u,v)=cq_N(v-u),
\]
where
\[
q_N(x):=
\begin{cases}
N^{\alpha-1}\rho(0,x)^{-\alpha}, & x\neq 0,\\
0, & x=0.
\end{cases}
\]
Let
\[
a_N(m):=\sum_{x\in T_N}q_N(x)e^{2\pi imx/N},
\qquad m\in T_N,
\]
be the discrete Fourier transform of $q_N$.
By symmetry, $a_N(m)$ is real-valued and satisfies
$a_N(m)=a_N(N-m)$.

\begin{lemma}[Fourier estimates]\label{lem:fourier-estimates}
Let $0<\alpha<1$. There exists a constant $C>0$,
depending only on $\alpha$, such that
\begin{align}
    |a_N(m)|
    &\le C(1+m)^{\alpha-1},
    \label{eq:fourier-bound}\\
    |a_N(m)-a(m)|
    &\le CN^{\alpha-1},
    \label{eq:fourier-approx}
\end{align}
uniformly for $0\le m\le \lfloor N/2\rfloor$.
Moreover, as $m\to\infty$,
\begin{equation}\label{eq:fourier-asymptotic}
    a(m)=A_\alpha m^{\alpha-1}+O(m^{-1}),
\end{equation}
where $a(m)$ and $A_\alpha$ are defined in
\eqref{def:am} and \eqref{def:Aalpha}.
\end{lemma}

\begin{proof}
Write $L=\lfloor N/2\rfloor$ and define
\[
b_N(m):=2N^{\alpha-1}
\sum_{r=1}^{L}r^{-\alpha}e^{2\pi imr/N}.
\]
By symmetry of $q_N$,
\[
a_N(m)=\operatorname{Re}b_N(m)+O(N^{-1}),
\]
where the error accounts for the antipodal point
when $N$ is even.

\medskip
\noindent
\textit{Proof of \eqref{eq:fourier-bound}.}
For $1\le m\le L$, set $M=\lfloor N/m\rfloor$.
Splitting the sum at $M$, we have
\[
N^{\alpha-1}
\sum_{r=1}^{\min\{M,L\}}r^{-\alpha}
\le CN^{\alpha-1}M^{1-\alpha}
\le Cm^{\alpha-1}.
\]
On the other hand, the geometric sum formula gives
\[
\sup_{1\le i\le j\le L}
\left|\sum_{r=i}^{j}e^{2\pi imr/N}\right|
\le \frac{2}{|1-e^{2\pi im/N}|}
\le C\frac{N}{m}.
\]
Hence, by Abel summation and the monotonicity of
$r^{-\alpha}$, whenever $M<L$,
\[
N^{\alpha-1}
\left|\sum_{r=M+1}^{L}
r^{-\alpha}e^{2\pi imr/N}\right|
\le CN^{\alpha-1}M^{-\alpha}\frac{N}{m}
\le Cm^{\alpha-1}.
\]
Consequently,
$|b_N(m)|\le Cm^{\alpha-1}$.
Since $b_N(0)=O(1)$,
\eqref{eq:fourier-bound} follows.

\medskip
\noindent
\textit{Proof of \eqref{eq:fourier-approx}.}
Define the step function
\[
g_N(u):=
\begin{cases}
(r/N)^{-\alpha},
& (r-1)/N<u\le r/N,\quad 1\le r\le L,\\
0, & L/N<u\le 1/2.
\end{cases}
\]
By monotonicity of $u^{-\alpha}$,
\[
\int_0^{1/2}|g_N(u)-u^{-\alpha}|\,du
=O(N^{\alpha-1}).
\]
Writing
\[
b(m):=2\int_0^{1/2}u^{-\alpha}e^{2\pi imu}\,du,
\]
direct integration over each grid interval yields
\[
2\int_0^{1/2}g_N(u)e^{2\pi imu}\,du
=h(m/N)b_N(m),
\]
where
\[
h(s):=\frac{1-e^{-2\pi is}}{2\pi is},
\qquad h(0):=1.
\]
It follows that
\[
|h(m/N)b_N(m)-b(m)|
\le CN^{\alpha-1}.
\]
Since $|1-h(s)|\le C|s|$ for $0\le s\le 1/2$,
we obtain, for $1\le m\le L$,
\begin{align*}
|b_N(m)-b(m)|
&\le CN^{\alpha-1}
   +C\frac{m}{N}|b_N(m)|\\
&\le CN^{\alpha-1}+C\frac{m^\alpha}{N}\\
&\le CN^{\alpha-1}.
\end{align*}
The same bound holds for $m=0$ since $h(0)=1$.
Taking real parts proves \eqref{eq:fourier-approx}.

\medskip
\noindent
\textit{Proof of \eqref{eq:fourier-asymptotic}.}
By a change of variables,
\[
a(m)=2(2\pi m)^{\alpha-1}
\int_0^{\pi m}v^{-\alpha}\cos v\,dv.
\]
Using the identity in \cite[3.764.1]{GR}
\[
\int_0^\infty v^{-\alpha}\cos v\,dv
=\Gamma(1-\alpha)\sin(\pi\alpha/2)
\]
and the estimate
\[
\int_{\pi m}^{\infty}v^{-\alpha}\cos v\,dv
=O(m^{-\alpha}),
\]
which follows by integration by parts, we obtain
\[
a(m)=A_\alpha m^{\alpha-1}+O(m^{-1}).
\]
This completes the proof.
\end{proof}

\subsection{Proof of Theorem~\ref{thm:main_cycles}}

\begin{proof}
We define the convolution on $T_N$ by
\[
(f*g)(x):=\sum_{y\in T_N}f(y)g(x-y),
\]
and write $q_N^{*s}$ for the $s$-fold convolution
of $q_N$.

\medskip
\noindent
\textit{Reduction to weighted closed walks.}
Since each $k$-cycle corresponds to exactly $2k$
ordered simple closed walks, by independence,
\[
2k\mathbb E[C_k]
=
c^k
\sum_{\substack{x_0,\ldots,x_{k-1}\in T_N\\
                x_0,\ldots,x_{k-1}\text{ distinct}}}
\prod_{i=0}^{k-1}q_N(x_{i+1}-x_i),
\qquad x_k=x_0.
\]
For $s\ge2$, let $W_s$ denote the total weight of all closed walks of length $s$ in the complete graph on $T_N$, each walk being weighted by the product of the connection probabilities along its steps:
\[
W_s:=\sum_{\substack{x_0,\dots,x_{s-1}\in T_N\\ x_s=x_0}}\ \prod_{i=1}^{s}p(x_{i-1},x_i).
\]
Writing $y_i:=x_i-x_{i-1}$, a closed walk corresponds bijectively to its starting point $x_0$ together with increments $y_1,\dots,y_s$ satisfying $y_1+\dots+y_s=0$. Since $p(x_{i-1},x_i)=c\,q_N(y_i)$ and
\[
q_N^{*s}(0)=\sum_{\substack{y_1,\dots,y_s\in T_N\\ y_1+\dots+y_s=0}}\ \prod_{i=1}^{s}q_N(y_i),
\]
we obtain
\begin{equation}\label{eq:Ws-def}
W_s=Nc^s q_N^{*s}(0).
\end{equation}
Moreover, using the Fourier basis on the group to represent the indicator
$\mathbf 1\{y_1+\dots+y_s=0\}=N^{-1}\sum_{m\in T_N}e^{2\pi i m(y_1+\dots+y_s)/N}$,
the sum defining $q_N^{*s}(0)$ factorises:
\[
q_N^{*s}(0)
=\frac1N\sum_{m\in T_N}\prod_{i=1}^{s}\Big(\sum_{y_i\in T_N}q_N(y_i)e^{2\pi i m y_i/N}\Big)
=\frac1N\sum_{m=0}^{N-1}a_N(m)^s.
\]
Hence
\begin{equation}\label{eq:Wk-fourier}
W_s=c^s\sum_{m=0}^{N-1}a_N(m)^s.
\end{equation}

Removing the distinctness constraint gives
\begin{equation}\label{eq:cycle-decomposition}
2k\mathbb E[C_k]=W_k-R_k,
\end{equation}
where $R_k\ge0$ is the contribution of non-simple
closed walks.

If $x_i=x_j$ for some $0\le i<j\le k-1$,
the corresponding walk splits into two closed walks
of lengths $j-i$ and $k-(j-i)$.
Since $q_N(0)=0$, both lengths must be at least two
for the contribution to be nonzero.
Thus, by a union bound,
\begin{equation}\label{eq:remainder-bound}
0\le R_k
\le \frac{1}{N}
\sum_{s=2}^{k-2}(k-s)W_sW_{k-s},
\end{equation}
where the sum is zero when $k=3$.

\medskip
\noindent
\textit{Asymptotics of $W_k$.}
Recall that \eqref{eq:Wk-fourier},
\begin{equation}
W_s=c^s\sum_{m=0}^{N-1}a_N(m)^s. \notag
\end{equation}
Write $\beta:=1-\alpha$.
By symmetry of $a_N$ and
Lemma~\ref{lem:fourier-estimates},
\begin{align}
W_s
&\le C\sum_{m=0}^{\lfloor N/2\rfloor}
(1+m)^{-s\beta}\notag\\
&=
\begin{cases}
O(1), & s\beta>1,\\
O(\log N), & s\beta=1,\\
O(N^{1-s\beta}), & s\beta<1.
\end{cases}
\label{eq:Ws-upper}
\end{align}

If $k\beta>1$, dominated convergence yields
\[
W_k
=c^k\left(a(0)^k+
2\sum_{m=1}^{\infty}a(m)^k\right)+o(1),
\]
where the series converges absolutely.

If $k\beta=1$, Lemma~\ref{lem:fourier-estimates}
and the inequality
\[
|x^k-y^k|
\le k|x-y|\max\{|x|,|y|\}^{k-1}
\]
give
\[
|a_N(m)^k-a(m)^k|
\le CN^{-\beta}(1+m)^{-(k-1)\beta}.
\]
Consequently,
\[
\sum_{m=0}^{\lfloor N/2\rfloor}
|a_N(m)^k-a(m)^k|
=O(1).
\]
Moreover, by \eqref{eq:fourier-asymptotic},
\[
a(m)^k
=\frac{A_\alpha^k}{m}
+O(m^{-1-\alpha}).
\]
Together with \eqref{eq:Wk-fourier} and symmetry,
this implies
\[
W_k=2c^k A_\alpha^k\log N+O(1).
\]
Finally, if $k\beta<1$, \eqref{eq:Ws-upper} gives
\[
W_k=O(N^{1-k\beta}).
\]

\medskip
\noindent
\textit{Control of $R_k$ and conclusion.}
Suppose first that $k\beta>1$. For every
$2\le s\le k-2$,
\[
(1-s\beta)_+
+(1-(k-s)\beta)_+<1,
\]
where $x_+:=\max\{x,0\}$.
Hence, by \eqref{eq:Ws-upper},
\[
\frac{W_sW_{k-s}}{N}
=
O\left(
N^{-1+(1-s\beta)_+
+(1-(k-s)\beta)_+}(\log N)^2
\right)
=o(1).
\]
It follows from \eqref{eq:remainder-bound}
that $R_k=o(1)$.

If $k\beta=1$, then $s\beta<1$ and
$(k-s)\beta<1$ for every $2\le s\le k-2$.
Consequently,
\[
\frac{W_sW_{k-s}}{N}
=O\left(
N^{1-k\beta}
\right)
=O(1),
\]
and thus $R_k=O(1)$.
Combining these estimates with
\eqref{eq:cycle-decomposition} proves the first
two assertions.

Finally, suppose that $k\beta<1$.
Since $R_k\ge0$,
\[
\mathbb E[C_k]\le\frac{W_k}{2k}
=O(N^{1-k\beta}).
\]
For the lower bound, restricting the sum over
ordered simple closed walks to those of the form
\[
x,\ x+1,\ \ldots,\ x+k-1,\ x,
\qquad x\in T_N,
\]
we obtain, for all sufficiently large $N$,
\[
\mathbb E[C_k]
\ge
\frac{N}{2k}p(1)^{k-1}p(k-1)
=
\frac{c^k}{2k(k-1)^\alpha}
N^{1-k\beta}.
\]
This completes the proof.
\end{proof}

\subsection{Proof of Proposition~\ref{pro:5.6.1}}

\begin{proof}
Since $\alpha<2/3$, Theorem~\ref{thm:main_cycles} gives
\[
    \gamma_k
    =
    \frac{\lambda^k}{2k}
    \left[
        1+2\sum_{m=1}^{\infty}
        \left(\frac{a(m)}{a(0)}\right)^k
    \right],
\]
where we have used $ca(0)=\lambda$.

By the definition of $a(m)$, we have
\[
    |a(m)|<a(0), \qquad m\geq 1.
\]
Moreover, Lemma~\ref{lem:fourier-estimates} yields
$a(m)=O(m^{\alpha-1})$. Since $\alpha<2/3$,
\[
    \sum_{m=1}^{\infty}
    \left|\frac{a(m)}{a(0)}\right|^3
    <\infty.
\]
Hence, by dominated convergence,
\[
    \sum_{m=1}^{\infty}
    \left(\frac{a(m)}{a(0)}\right)^k
    \longrightarrow 0
    \qquad\text{as }k\to\infty.
\]
It follows that
\[
    \gamma_k=\frac{\lambda^k}{2k}(1+o(1)).
\]
The summability criterion then follows by limit comparison
with the series $\sum_{k\geq 3}\lambda^k/k$.
\end{proof}

\subsection{Proof of Theorem~\ref{thm:poisson}}\label{proof-poi}

We first establish two auxiliary lemmas for controlling
overlapping cycle configurations.

\begin{lemma}[Structural reduction]
\label{lem:structural_reduction}
Let $H$ be the union of finitely many simple cycles.
Then there exists a sequence of graphs
\[
    H=H_0\supsetneq H_1\supsetneq\cdots
    \supsetneq H_r=S
\]
with the following properties:
\begin{enumerate}
    \item For each $i=1,\dots,r$, the deleted edge set
    $H_{i-1}\setminus H_i$ is a simple path with distinct
    endpoints in $V(H_i)$ and internal vertices outside
    $V(H_i)$.

    \item The terminal graph $S$ can be decomposed into
    edge-disjoint simple cycles.

    \item If $H$ contains two distinct simple cycles
    sharing an edge, then $r\geq 1$.
\end{enumerate}
Moreover, $r\leq |H|$.
\end{lemma}

\begin{proof}
Starting from $H$, repeatedly delete a simple path
whose distinct endpoints have degree at least three
and whose internal vertices have degree two in the
current graph. A path of length one is allowed.

Since $H$ is a union of cycles, its minimum degree
is at least two. This property is preserved at each
deletion: the degrees of the endpoints decrease by one,
while the internal vertices become isolated and are
removed.

The procedure terminates after at most $|H|$ steps.
Let $S$ denote the resulting graph.

Every connected component of $S$ contains at most one
vertex of degree greater than two. Indeed, otherwise choose two vertices of degree greater than two in the same component at minimal graph distance, and a shortest path between them; its internal vertices have degree two, so this path could still be deleted, contradicting the termination of the procedure.

Suppose some vertex $v$ of $S$ has odd degree. Since every vertex of $S$ has degree at least two, $\deg_S(v)\ge 3$. By the handshaking lemma~\cite[Proposition~1.2.1]{DiestelGraphTheory} applied to the connected component of $S$ containing $v$, this component contains another vertex $v'\neq v$ of odd degree, and hence $\deg_S(v')\ge 3$. This contradicts the fact that every connected component of $S$ contains at most one vertex of degree greater than two. Therefore all vertex degrees in $S$ are even, and $S$ admits a decomposition into edge-disjoint simple cycles, see ~\cite[Theorem~1.8.1]{DiestelGraphTheory}.

Furthermore, every connected component of $S$ is either
a simple cycle or a union of simple cycles sharing only
one common vertex. In particular, no two distinct
simple cycles in $S$ share an edge.

Consequently, if $H$ contains two distinct simple cycles
sharing an edge, at least one deletion must have
been performed.
\end{proof}

For an edge set $H\subset K_N$, write
\[
    w_N(H):=\prod_{e\in H}p(e).
\]
By independence, $w_N(H)$ is the probability that
all edges of $H$ are present.

Let $\mathcal C_k$ denote the collection of all
$k$-cycles on $T_N$.

\begin{lemma}[Overlapping contribution]
\label{lem:overlap}
Assume $\alpha<2/3$. For fixed integers $k\geq 3$
and $\ell\geq 2$, we have
\[
    \sum_{\substack{
        (L_1,\dots,L_\ell)\in\mathcal C_k^\ell\\
        L_1,\dots,L_\ell\ \mathrm{distinct}\\
        L_i\cap L_j\neq\emptyset
        \text{ for some }i\neq j
    }}
    w_N\left(\bigcup_{i=1}^{\ell}L_i\right)
    =
    O(N^{-(1-\alpha)}).
\]
\end{lemma}

\begin{proof}
Set $M:=k\ell$ and $\beta:=1-\alpha$.

For $s \ge 1$, define the $s$-step connection kernel by
\[
  p^{(s)}(u,v) := c^s q_N^{*s}(v-u).
\]
Since $\|q_N\|_\infty = N^{-\beta}$ and $\|q_N\|_1 = \lambda_N/c = O(1)$ by
Proposition~\ref{thm:cf-poisson}, the inequality $\|f*g\|_\infty \le \|f\|_\infty \|g\|_1$ and
induction on $s$ give $\|q_N^{*s}\|_\infty \le N^{-\beta}\|q_N\|_1^{s-1}$. Set
\[
  \varepsilon_N := \max_{1\le s\le M}\, \sup_{u,v\in\mathbb{T}_N} p^{(s)}(u,v).
\]
Then
\[
  \varepsilon_N \le N^{-\beta} \max_{1\le s\le M} c^s \|q_N\|_1^{s-1}
  \le C_M N^{-\beta},
\]
where $C_M$ depends only on $c$, $\alpha$ and $M$.

\medskip
\noindent\emph{Terminal-graph contribution.}
Let $\mathfrak S_M$ denote the collection of graphs
with at most $M$ edges that admit a decomposition
into edge-disjoint simple cycles.

Every $S\in\mathfrak S_M$ can be written as
\[
    S=D_1\cup\cdots\cup D_m,
\]
where the $D_i$ are edge-disjoint cycles of lengths
$j_i\geq 3$ satisfying $\sum_{i=1}^m j_i\leq M$.
Consequently,
\[
    w_N(S)=\prod_{i=1}^m w_N(D_i).
\]
Summing over all possible cycle decompositions
and dropping the edge-disjointness constraint gives
\[
    \sum_{S\in\mathfrak S_M}w_N(S)
    \leq
    1+
    \sum_{\substack{
        m\geq 1,\ j_1,\dots,j_m\geq 3\\
        j_1+\cdots+j_m\leq M
    }}
    \prod_{i=1}^m\mathbb E[C_{j_i}].
\]
Since $\alpha<2/3$, Theorem~\ref{thm:main_cycles}
implies that $\mathbb E[C_j]=O(1)$ for every
fixed $j\geq 3$. Hence
\begin{equation}
    \label{eq:terminal_mass}
    \sum_{S\in\mathfrak S_M}w_N(S)=O(1).
\end{equation}

\medskip
\noindent\emph{Reconstruction of overlapping unions.}
Let $H$ be the union of an overlapping tuple of
distinct $k$-cycles. By
Lemma~\ref{lem:structural_reduction}, $H$ can be
reduced to some $S\in\mathfrak S_M$ by deleting
at least one and at most $M$ simple paths.

Reversing the reduction, $H$ can be reconstructed
from $S$ by successively adding simple paths of
length at most $M$, whose endpoints belong to the
current graph and whose internal vertices are new.

For fixed endpoints $u,v$ and length $s$, summing
the weights of all admissible added paths gives
\[
    \sum_{\substack{
        \gamma:u\to v\\|\gamma|=s
    }}
    \prod_{e\in\gamma}p(e)
    \leq p^{(s)}(u,v)
    \leq \varepsilon_N.
\]
At each step, the numbers of possible endpoints
and path lengths are bounded in terms of $M$ only.
Thus, for a fixed terminal graph $S$, the total
weight of all admissible reconstructions involving
$r$ additions is bounded by
\[
    w_N(S)(C_M\varepsilon_N)^r.
\]
Summing over $1\leq r\leq M$, we obtain
\[
    w_N(S)\sum_{r=1}^M(C_M\varepsilon_N)^r
    =
    O(\varepsilon_N)w_N(S).
\]

Finally, since $|H|\leq M$, the number of ordered
$\ell$-tuples of $k$-cycles having union $H$
is bounded by a constant depending only on
$k$ and $\ell$.

Summing over all terminal graphs and using
\eqref{eq:terminal_mass}, the total overlapping
contribution is therefore bounded by
\[
    O(\varepsilon_N)
    \sum_{S\in\mathfrak S_M}w_N(S)
    =
    O(N^{-\beta}).
\]
This completes the proof.
\end{proof}

\begin{proof}[Proof of Theorem~\ref{thm:poisson}]
Write
\[
    \gamma_{k,N}:=\mathbb E[C_k]
    =\sum_{L\in\mathcal C_k}w_N(L).
\]
By Theorem~\ref{thm:main_cycles},
$\gamma_{k,N}\to\gamma_k$.

We prove convergence of the factorial moments.
For each fixed $\ell\geq 2$,
\[
    \mathbb E[(C_k)_\ell]
    =
    \sum_{\substack{
        (L_1,\dots,L_\ell)\in\mathcal C_k^\ell\\
        L_1,\dots,L_\ell\ \mathrm{distinct}
    }}
    w_N\left(\bigcup_{i=1}^\ell L_i\right).
\]
For every tuple of cycles,
\[
    0\leq
    w_N\left(\bigcup_{i=1}^\ell L_i\right)
    -\prod_{i=1}^\ell w_N(L_i)
    \leq
    w_N\left(\bigcup_{i=1}^\ell L_i\right),
\]
where the difference is zero if the cycles are
pairwise edge-disjoint.

Hence Lemma~\ref{lem:overlap} gives
\[
    \mathbb E[(C_k)_\ell]
    =
    \sum_{\substack{
        (L_1,\dots,L_\ell)\in\mathcal C_k^\ell\\
        L_1,\dots,L_\ell\ \mathrm{distinct}
    }}
    \prod_{i=1}^\ell w_N(L_i)
    +O(N^{-(1-\alpha)}).
\]

On the other hand, the contribution of tuples with
repeated cycles to $(\gamma_{k,N})^\ell$ is bounded by
\[
    \binom{\ell}{2}
    (\gamma_{k,N})^{\ell-2}
    \sum_{L\in\mathcal C_k}w_N(L)^2.
\]
Since
\[
    \sum_{L\in\mathcal C_k}w_N(L)^2
    \leq
    \gamma_{k,N}
    \sup_{L\in\mathcal C_k}w_N(L)
    =
    O(N^{-k(1-\alpha)}),
\]
we conclude that
\[
    \mathbb E[(C_k)_\ell]
    =
    (\gamma_{k,N})^\ell
    +O(N^{-(1-\alpha)}).
\]
Therefore, for every fixed $\ell\geq 1$,
\[
    \mathbb E[(C_k)_\ell]\longrightarrow\gamma_k^\ell.
\]
The factorial moment criterion for Poisson convergence
\cite[Corollary~6.8]{RG_JLR} yields
\[
    C_k\xrightarrow{d}\operatorname{Poisson}(\gamma_k).
\]
\end{proof}

\section*{Acknowledgements}
This paper is based on the author's master's thesis The Cycles in Geometric Random Graphs on Discrete Circle, written at Lund University under the supervision of Professor Tatyana Turova. The author thanks Professor Tatyana Turova for suggesting the problem and for many helpful discussions.

\bibliographystyle{abbrv}
\bibliography{refs}

\end{document}